\documentclass[12pt,letterpaper,leqno]{article}
\usepackage[T1]{fontenc}
\usepackage{lmodern}
\usepackage{amsfonts,amsmath,amssymb,amsthm,mathrsfs}
\usepackage[left=72pt,textwidth=440pt,top=110pt,textheight=600pt,footskip=30pt]{geometry}
\usepackage{microtype}
\usepackage{xcolor}

\usepackage[unicode,hidelinks,hypertexnames=false]{hyperref}
\usepackage{bookmark}
\usepackage{tikz,needspace,mathtools}
\hypersetup{pdftitle={Failure of the Logarithmic Sobolev Inequality on the Hyperbolic Loop Space},pdfauthor={}}
\allowdisplaybreaks[1]
\newtheorem{thm}{Theorem}[section]
\newtheorem{cor}[thm]{Corollary}
\newtheorem{lem}[thm]{Lemma}
\newtheorem{prp}[thm]{Proposition}

\theoremstyle{definition}
\newtheorem{exa}[thm]{Example}

\theoremstyle{definition}

\numberwithin{equation}{section} \theoremstyle{remark}
\newtheorem{rem}{Remark}[section]

\newenvironment{theorem}{\begin{thm}}{\end{thm}}
\newenvironment{lemma}{\begin{lem}}{\end{lem}}
\newenvironment{proposition}{\begin{prp}}{\end{prp}}

\title{{\bf Failure of the Logarithmic Sobolev Inequality on the Hyperbolic Loop Space}\footnote{Supported in
		part by  NNSFC (12571154).} }

\author{{\bf Xing Lin and Bo Wu}\\\\
	\footnotesize { School  of Mathematical Sciences, Fudan
		University, Shanghai 200433, China}\\
	{\footnotesize E-mail: wubo@fudan.edu.cn}}

\date{}

\begin{document}
	
	\maketitle
	
	\def\R{\mathbb R}
	\def\E{\mathbb E}
	\def\PP{\mathbb P}
	\def\dd{\text{\rm{d}}}
	\def\Ric{\text{\rm{Ric}}}
	\def\supp{\text{\rm{supp}}}
	\def\Var{\text{\rm{Var}}}
	\def\Ent{\text{\rm{Ent}}}
	\def\Hess{\text{\rm{Hess}}}
	\newcommand{\Osc}{\operatorname{Osc}}
	\newcommand{\Capacity}{\operatorname{Cap}}
	\newcommand{\Law}{\mathcal L}
	\newcommand{\vol}{\operatorname{vol}}
	\newcommand{\ind}{\mathbf 1}
	\newcommand{\Acore}{\mathcal A^{\circ}}
	\newcommand{\Eu}{\mathcal E}

	\newcommand{\arcosh}{\operatorname{arcosh}}
	\newcommand{\cD}{\mathbb D^{1,2}}
	\newcommand{\cE}{\mathcal E}
	\def\H{\mathbb H}
	\def\HH{\mathbb H}
	\def\EE{\mathbb E}
	\def\RR{\mathbb R}
	\def\d{\dd}
	\def\<{\langle}\def\>{\rangle}

	\begin{abstract}
In this paper, we establish a weak logarithmic Sobolev inequality for the Brownian bridge measure on the hyperbolic loop space:
$$\operatorname{Ent}_{\nu_o}(F^2)\le C_n\sqrt{\log(1/s)}\,\mathcal{E}(F,F)+s\|F\|_{\infty}^2,\qquad 0<s<s_n, F\in\mathbb{D}^{1,2}$$
for two positive constants $s_n, C_n$. We prove further that the rate $\sqrt{\log(1/s)}$ is optimal as $s\downarrow 0$. Consequently, the classical logarithmic Sobolev inequality does not hold for this Brownian bridge measure.

\end{abstract}

\vskip 1cm
	
	\section{Introduction}\label{sec:setup}
Let $(M,g)$ be a connected, complete, stochastically complete
$n$-dimensional Riemannian manifold and $\Delta$ {the} Laplacian operator on $M$. For a fixed point $o\in M$, let $U_t$ be the horizontal lift of the Brownian motion ($\frac12\Delta$-diffusion
process); that is,
$$\d U_t=\displaystyle\sum^{{n}}_{i=1}H_i(U_t)\circ\d B_t^i,\quad t\geq0,$$
where $U_0$ is an {orthonormal} basis of $T_oM$, $B^1_t,\cdots,B_t^{{n}}$
are independent one dimensional Brownian motions, $\{H_i\}_{i=1}^{{n}}$
is the standard {orthonormal} basis of horizontal vector fields. Let $O(M)$ be the orthonormal frame bundle of $M$ and $\pi: O(M) \rightarrow M$ be the canonical projection{. In} other words{,} a frame $u\in O(M)$ is a linear isometry from $\R^n$ to $T_{\pi(u)}M$. Then $X_t^o:=\pi(U_t)$ is a Brownian motion on $M$ with the initial value $o$.
Let
$\mu_o$ be the distribution of $X^o_{[0,1]}${. Thus,} $\mu_o$ is a
probability measure on the canonical path space
$$W_o=\{\gamma\in C([0,{1}];M):\gamma_0=o\}.$$
Let $\rho$ be the Riemannian distance on $M$. Then $W_o$ is a Polish
space under the \mbox{uniform distance}
$$\bar{\rho}(\gamma,\sigma):=\displaystyle\sup_{t\in[0,{1}]}\rho(\gamma_t,\sigma_t),\quad\gamma,\sigma\in W_o.$$

The based loop space over the time interval $[0,1]$ is
$$
 L_o(M)=\{\gamma\in W_o: \gamma(1)=o\},
$$
endowed with the topology of uniform convergence.
Define the set of cylinder functions:
$${\mathcal C}:=\Big\{{L_o(M)}\ni\gamma\mapsto f(\gamma_{t_1},\cdots,\gamma_{t_{{m}}}):\ {m}\geq1,
0<t_1<\cdots<t_{{m}}{{}<1},f\in C_b^\infty(M^{{m}})\Big\}.$$
Formally, the Brownian bridge measure $\nu_o$ {from $o$ to $o$ is given by}
$$
\nu_o(A){=}\mu_o\bigl(A\mid{\gamma(1)}=o\bigr),\qquad {A\in\mathcal B(W_o).}
$$
{Then $\nu_o(L_o(M))=1$.
Its finite-dimensional distributions are given by}
\begin{equation}\label{eq4.1}
\begin{split}
&\nu_o(F)=\frac{1}{p_1(o,o)}\int_{M^{{m}}}f\left(x_1,\dots,x_{{m}}\right)p_{t_1}(o,x_1)
\dots  p_{1-t_{{m}}}(x_{{m}},o)\d x_1 \dots \d x_{{m}},
\end{split}
\end{equation}
where $p_t(x,y)$ denotes the {heat} kernel {of $\tfrac12\Delta$
with respect to Riemannian volume $\d x$} on $M$ and $F\in {\mathcal C}$ with the expression
$F\left(\gamma\right)=f\left(\gamma(t_1),\cdots,\gamma(t_{{m}})\right)$.
{Let $X_t(\gamma)=\gamma_t$ for $\gamma\in W_o$ and $0\le t\le1$,
and let $(U_t)_{0\le t<1}$ be the horizontal lift of $X$ under $\nu_o$
starting at $U_0$.}

We next introduce the Cameron--Martin tangent structure and the
associated Malliavin gradient.
Let
$$
 \mathbb H=\left\{h\in C([0,1];\mathbb R^n):
 h_0=h_1=0,\quad h_t=\int_0^t h'_s\,\d s,\quad
 \|h\|_{\mathbb H}^2:=\int_0^1|h'_s|^2\,\d s<\infty\right\}.
$$
Then $\mathbb H$ is
a separable Hilbert space under $\<h,g\>_{{\mathbb H}}:=\int_0^{{1}} h_s'{\cdot}g_s'\d s,\
h,g\in \mathbb H.$ For any $F\in{\mathcal C}$ with
$F(\gamma):=f(\gamma_{t_1},\cdots,\gamma_{t_{{m}}})$ and any
$h\in\mathbb{H}$, let
\begin{equation}\label{c1.1}
D_hF(\gamma):=\displaystyle\sum^{{m}}_{i=1}\<\nabla_if({\gamma_{t_1},\ldots,\gamma_{t_m}}),U_{t_i}h_{t_i}\>,{\qquad \nu_o\text{-a.s.}}
\end{equation}
where $\nabla_i$ is the (usual) gradient operator in the $i$-th
component. We note that $D_h F$ is independent of the representation
of $F$. By the Riesz representation
theorem, there is a unique $DF\in \H$ such that
$$
 \langle DF,h\rangle_{\H}=D_hF,
 \qquad h\in \mathbb H.
$$
Writing
$\xi_i=U_{t_i}^{-1}\nabla_i f(X_{t_1},\ldots,X_{t_m})$,
we obtain the explicit formula
\begin{equation}\label{eq:gradient}
 \begin{aligned}
 D_tF:=\frac{d}{dt}(DF)_t
 &=\sum_{i=1}^m
   \big(\ind_{\{t<t_i\}}-t_i\big)\xi_i
   \quad\text{for a.e. }t\in[0,1],\\
 \|DF\|_{\H}^2
 &=\int_0^1|D_tF|^2\,dt.
 \end{aligned}
\end{equation}
We regard the time derivative
$D_{\cdot}F=(D_tF)_{0\le t\le1}$ as an element of
$L^2([0,1];\mathbb R^n)${.}
The Green kernel of the one-dimensional Dirichlet operator
$-d^2/dt^2$ is
$$
 g(s,t)=s\wedge t-st,\qquad s,t\in[0,1],
$$
and consequently
\begin{equation}\label{eq:timekernel}
 \|DF\|_{\H}^2
 =\sum_{i,j=1}^m g(t_i,t_j)\langle\xi_i,\xi_j\rangle_{\mathbb R^n}.
\end{equation}
Define the quadratic form
$$
 \mathcal E(F,G)
 =\int_{L_o(M)}\langle DF,DG\rangle_{\H}\,d\nu_o.
$$
The closability of this quadratic form has been established in
several geometric settings. For compact Riemannian manifolds,
Driver--R\"ockner \cite{DriverRockner1992} proved that the
Cameron--Martin gradient is closable under the pinned Wiener measure
and that the closure of the associated quadratic form is a
quasi-regular Dirichlet form. For real hyperbolic space, Aida
\cite{Aida2000} established the closability of the corresponding
quadratic form. For general Riemannian manifolds, Chen--Li--Wu
\cite{CLWunpublished} have obtained closability in a completed,
as yet unpublished~manuscript.

For brevity, we write $\cE(F)=\cE(F,F)$. In particular,
$\cE(F,F)=\int {\|DF\|_{\H}^2}\,d{\nu_o}$ for every $F\in\cD${, the closure of $\mathcal C$
in the norm $(\nu_o(F^2)+\cE(F,F))^{1/2}$.}
For a nonnegative integrable function $G$, write
$$
 \operatorname{Ent}_{\nu_o}(G)
 =\int_{L_o(M)}G\log G\,d\nu_o
  -\left(\int_{L_o(M)}G\,d\nu_o\right)
   \log\left(\int_{L_o(M)}G\,d\nu_o\right),
 \qquad 0\log0=0.
$$
The logarithmic Sobolev inequality associated with this
Dirichlet form would assert that
$$
 \operatorname{Ent}_{\nu_o}(F^2)\le C\cE(F,F)
$$
for some constant $C>0$ and all functions in the form domain.

We now specialize to the real hyperbolic space
$\HH^n$, whose sectional curvature is identically
$-1$, with $n\ge2$. {The} symbols
$L_o(\HH^n)$, $\nu_o$, $\cE$, and $\cD$ refer
{to} the based loop space, Brownian bridge measure, closed
Dirichlet form, and its domain associated with $\mathbb H^n$.
In this setting the Malliavin gradient is closable in $L^2(\nu_o)$,
as follows from the integration-by-parts theory for Brownian bridge
measures on hyperbolic loop spaces; see \cite{Aida2000,Aida}.
We denote the resulting closed Dirichlet form by $ (\cE,\cD) $.

\subsection{Functional inequalities on path and loop spaces}

The study of functional inequalities on spaces of continuous paths
has developed along two closely related directions: inequalities for
Wiener measure on path space and inequalities for pinned Wiener
measure on loop space. On path space over a Riemannian manifold,
Poincar\'e inequalities for the natural Cameron--Martin gradient were
established by Fang \cite{Fang1994}. Logarithmic Sobolev inequalities
were subsequently obtained by Aida--Elworthy \cite{AidaElworthy1995},
Hsu \cite{Hsu1997}, and Capitaine--Hsu--Ledoux
\cite{CapitaineHsuLedoux1997}, {the last of these} using martingale representation and
stochastic parallel translation. For pinned Brownian motion, Driver's
quasi-invariance theorem \cite{Driver1994} provides a basic tool for
the analysis of Cameron--Martin perturbations. These results form
part of the analytic background for the path-space gradient used in
this paper; see also Hsu's monograph \cite{Hsu} for a systematic
account of stochastic analysis on manifolds.

The corresponding problem on loop space is more delicate. The
endpoint constraint couples the whole path, while the topology and
the global geometry of the underlying manifold can affect the
connectedness and the spectral properties of the loop space. In the
setting of loop groups, Gross \cite{Gross1991} already showed that
logarithmic Sobolev inequalities may require additional terms.
For loop spaces over compact Riemannian manifolds, potential-corrected
logarithmic Sobolev inequalities were obtained by Gong--Ma
\cite{GongMa1998}; related inequalities and loop-space differential
calculus were developed by Aida \cite{Aida1996,Aida1998irr,Aida2000}.
In particular, the topology cannot in general be ignored: when the
underlying manifold is not simply connected, different components of
the loop space can give rise to nonconstant functions of zero energy,
which obstruct a Poincar\'e inequality; see Aida
\cite{Aida1998irr}. On the other hand, Eberle
\cite{Eberle} constructed examples of simply connected compact
manifolds for which the loop-space Dirichlet form has no spectral gap.
Thus simple connectivity alone does not guarantee a spectral-gap
inequality.

There are also positive results at the level of weaker spectral
properties. Aida established a weak spectral-gap property under a
simple-connectivity assumption \cite{Aida1998gap}. Eberle developed
local spectral-gap estimates and estimates on discretized loop spaces
\cite{EberleLocal,EberleDiscretized}. A useful formulation of this
weaker phenomenon is the weak Poincar\'e inequality
\begin{equation}\label{eq:intro-weak-poincare}
 \operatorname{Var}_{\nu_o}(F)
 \le \beta_{\mathrm{WP}}(s)\,\cE(F,F)
       +s\|F\|_\infty^2,\qquad 0<s<s_0,
\end{equation}
where $\beta_{\mathrm{WP}}$ is non-increasing. Under the standard
hypotheses for a Dirichlet form, the weak spectral-gap property is
equivalent to such a weak Poincar\'e inequality; see R\"ockner--Wang
\cite{RockerWang} and Wang \cite{Wang2004}. Chen, Li and Wu
\cite{CLW2011} obtained a concrete weak Poincar\'e estimate on loop
space over a simply connected compact manifold with strictly positive
Ricci curvature: for every $\alpha>0$, the coefficient can be
taken of order $s^{-\alpha}$ for sufficiently small $s$.
Their proof combines local estimates on pinned paths, subdivision of
the bridge, and Poincar\'e inequalities for the associated path-space
and finite-dimensional distributions. Weak Poincar\'e inequalities
have also been used to obtain spectral information for Schr\"odinger
operators; see Aida \cite{Aida2001}. These results provide important
context for quantitative inequalities on loop spaces, although the
variance inequality \eqref{eq:intro-weak-poincare} is distinct from
the entropy inequality~studied here.

\subsection{The hyperbolic loop-space problem}

We now turn to the based loop space over real hyperbolic space
$\HH^n$, $n\ge2$, with sectional curvature $-1$,
and let $\nu_o$ be the Brownian bridge measure on $L_o(\HH^n)$. Aida
\cite[Theorem~4.5]{Aida2000} proved a weighted logarithmic Sobolev
inequality for this measure. In the notation of this paper, it has
the form
\begin{equation}\label{eq:aida-weighted-intro}
 \operatorname{Ent}_{\nu_o}(F^2)\le
 \int_{L_o(\HH^n)}\left(C_1(n)+C_2(n)
       \sup_{0\le t\le1}{\rho}(o,X_t)^2\right)
       {\|DF\|_{\H}^2}\,d\nu_o,
\end{equation}
for smooth cylinder functions. The coefficient in front of the
energy is therefore unbounded and grows quadratically with the
maximal distance of the loop from its base point. Such a weight is
natural in the noncompact setting, but it does not yield an ordinary
logarithmic Sobolev inequality with a constant coefficient.

For the same hyperbolic loop space, Chen, Li and Wu
\cite[Theorem~2.2]{CLW} established a Poincar\'e inequality. Their
truncation argument, together with the weighted estimate
\eqref{eq:aida-weighted-intro} and a Gaussian tail estimate for the
maximal distance, also yields a weak logarithmic Sobolev inequality
with coefficient of order $\log(1/s)$; see
\cite[Lemma~2.3 and (2.7)]{CLW}. Aida later gave another proof of
the spectral-gap result and studied the asymptotic behavior of
spectral gaps for a class of loop spaces that includes hyperbolic
spaces \cite{Aida}. {These results leave open} the precise small-$s$ order of the optimal
coefficient in the weak logarithmic Sobolev inequality.

It is useful to distinguish this hyperbolic problem from the weak
Poincar\'e inequality of Chen--Li--Wu \cite{CLW2011}. The latter
concerns pinned Wiener measures on compact manifolds with positive
Ricci curvature and controls variance, whereas the present paper
concerns entropy on a noncompact manifold of strictly negative
curvature. The two theories share some path-space tools, but neither
result directly implies the other. More generally, Eberle's examples
\cite{Eberle} demonstrate that the validity of spectral-gap
inequalities can depend sensitively on the geometry and topology of
the underlying loop space.

\subsection{Main results and proof strategy}

{For $\gamma\in L_o(\mathbb H^n)$, set}
$$
 {r_t(\gamma)=\rho(o,\gamma(t)),\qquad
 r_*(\gamma)=\max_{0\le t\le1}r_t(\gamma),\qquad
 Q(\gamma)=1+r_*(\gamma).}
$$
Our first result improves the quadratic weight in
\eqref{eq:aida-weighted-intro} to a linear one: there is a constant
$C_n>0$, depending only on the dimension, such that
\begin{equation}\label{eq:intro-linear}
 \operatorname{Ent}_{\nu_o}(F^2)
 \le C_n\int_{L_o(\mathbb H^n)}Q{\|DF\|_{\H}^2}\,d\nu_o
\end{equation}
for every {real-valued $F\in\cD\cap L^\infty(\nu_o)$}.
The main point is a sharper estimate for the random linear operator
in Aida's martingale representation. The usual operator-norm bound,
when squared, gives a quadratic weight in $Q$. We instead exploit
the structure of its evolution equation and the decomposition of the
logarithmic heat-kernel Hessian to obtain a pathwise {bound on the
squared operator norm that is} linear
in $Q$. Since $Q$ has a Gaussian tail under the hyperbolic
Brownian bridge measure, truncating at a level of order
$\sqrt{\log(1/s)}$ converts \eqref{eq:intro-linear} into
\begin{equation}\label{eq:intro-weak}
 \operatorname{Ent}_{\nu_o}(F^2)
 \le C_n\sqrt{\log(1/s)}\,\cE(F,F)
       +s\|F\|_\infty^2,
 \qquad 0<s<s_n,
\end{equation}
for all $F\in\cD\cap L^\infty(\nu_o)$. This is the upper bound
in Theorem~\ref{thm:main}.

We also prove that the order in \eqref{eq:intro-weak} is optimal.
For $L$ large, we choose three \mbox{observation times}
$$
 t_1=\frac12-\frac1L,\qquad
 t_2=\frac12,\qquad
 t_3=\frac12+\frac1L,
$$
and construct a product of three nonnegative smooth one-point
cylinder functions concentrated near three suitably chosen points
in a totally geodesic copy of $\mathbb H^2$.
{By localizing the three observations at a distance of order $L$
from the base point, we obtain an entropy lower bound of order $L^2$.}
The Green matrix
$\big({g(t_i,t_j)}\big)_{i,j=1}^3$ admits a rank-one
factorization plus a small diagonal remainder. We choose the three
spatial factors so that their leading gradients cancel {when transported
along the reference broken geodesic to its middle vertex}. A change of measure of
Girsanov type then makes the {free Brownian motion on the middle interval} follow a prescribed broken
geodesic with controlled fluctuations of both the path and its
parallel frame. The resulting normalized test functions $F_L$
satisfy, for constants depending only on $n$,
$$
 \operatorname{Ent}_{\nu_o}(F_L^2)\ge c_nL^2,\qquad
 \cE(F_L,F_L)\le C_nL,\qquad
 \|F_L\|_\infty^2\le e^{L^2}.
$$
Taking $s=e^{-L^2}$ gives the matching lower bound for the least
admissible coefficient. In particular, if
$\beta_{\infty,*}(s)$ denotes the optimal coefficient in the
weak logarithmic Sobolev inequality with remainder
$s\|F\|_\infty^2$, then
$$
 c_n\sqrt{\log(1/s)}
 \le \beta_{\infty,*}(s)
 \le C_n\sqrt{\log(1/s)}
$$
for all sufficiently small $s$. This proves Theorem~\ref{thm:sharp}
and rules out the ordinary logarithmic Sobolev inequality, even
though the Poincar\'e inequality is valid.

The paper is organized as follows. Section~\ref{sec:positive}
proves the linear-weight logarithmic Sobolev inequality and derives
the upper bound in \eqref{eq:intro-weak}. Section~\ref{sec:negative}
constructs the three-time test functions, establishes the required
parallel-transport estimate, and proves the matching~lower bound.

\section{A Weak Logarithmic Sobolev Inequality}\label{sec:positive}
Throughout this section, $\HH^n$ ($n\ge2$) is the hyperbolic
space of sectional curvature $-1$, $o\in \HH^n$ is a fixed base point, and
$\nu_o$ denotes the Brownian bridge measure on $[0,1]$ from $o$ to $o$.
{Recall that}
$$
 r_t=\rho(o,X_t),\qquad r_*=\max_{0\le t\le1}r_t,\qquad Q=1+r_*.
$$
{By Aida \cite[Lemma~7.1]{Aida}, there exist constants
$\alpha_n,R_n>0$ such that
\begin{equation}\label{eq:tail}
 \nu_o(Q\ge R)\le e^{-\alpha_n R^2},\qquad R\ge R_n .
\end{equation}}
By a weighted logarithmic Sobolev inequality with weight
$W\colon L_o(\HH^n)\to[0,\infty)$ we mean an estimate of the form
$$
 \Ent_{\nu_o}(F^2)\le \nu_o\big(W{\|DF\|_{\H}^2}\big),\qquad F\in\mathcal C.
$$
Aida's inequality
\cite[Theorem~4.5]{Aida2000} {(see also \cite[Theorem~2.1, (2.5)]{CLW})} gives
\begin{equation}\label{eq:aida-weighted-sec2}
 \Ent_{\nu_o}(F^2)
 \le \nu_o\!\left[(a_n+b_n r_*^2){\|DF\|_{\H}^2}\right]
 \le C_n\,\nu_o(Q^2{\|DF\|_{\H}^2}),
 \qquad F\in\mathcal C,
\end{equation}
for some constants $a_n,b_n>0$. In Proposition~\ref{prop:weighted} we
replace the quadratic weight $Q^2$ by the linear weight $Q$. A cut-off
argument then yields the following weak logarithmic Sobolev inequality.

\subsection{An improved weighted logarithmic Sobolev inequality}
\label{subsec:weight}
To state the result, we first recall some notation from \cite{Aida2000}.
Let $(\mathcal F_t)$ be the usual augmentation of the canonical
filtration with respect to $\nu_o$. The {martingale part of the} bridge anti-development has the form
$$
 W_t=\int_0^t U_s^{-1}\circ dX_s
       -\int_0^t U_s^{-1}\nabla\log p_{1-s}(X_s,o)\,ds,
 \qquad t<1.
$$
It extends to a standard $\mathbb R^n$-valued Brownian motion
on $[0,1]$ under $\nu_o$. Identify symmetric covariant
$2$-tensors with self-adjoint endomorphisms using the metric, and
set
$$
 K_t=U_t^{-1}
 \left(\nabla^2\log p_{1-t}(o,\cdot)
             -\tfrac12\Ric^\sharp\right)(X_t)U_t,
 \qquad 0\le t<1.
$$
The symmetry of the heat kernel makes this consistent with the
drift of the bridge above. For $X_t\ne o$, let $P_t^\perp$ be the orthogonal projection
onto the orthogonal complement of $U_t^{-1}\nabla {\rho}(o,\cdot)(X_t)$ in
$\mathbb R^n$, and set
$$
 M_t=(r_t\coth r_t-1)P_t^\perp,
 \qquad N_t=I+M_t.
$$
At $X_t=o$, define $M_t=0$ and $N_t=I$; these definitions
agree with the continuous extension of the Hessian of
${\rho}(o,\cdot)^2/2$. In fact, the hyperbolic Hessian formula is
$$
 U_t^{-1}\nabla^2\!\left(\frac{{\rho}(o,\cdot)^2}{2}\right)(X_t)U_t
 =I+(r_t\coth r_t-1)P_t^\perp=N_t.
$$
The heat-kernel Hessian estimate
\cite[Lemma~3.9(2), (3.20)]{Aida} implies
$$
 \sup_{0<u\le1,\,x\in \HH^n}
 \left\|\nabla^2\log p_u(o,\cdot)(x)
       +\frac1u\nabla^2\!\left(\frac{{\rho}(o,\cdot)^2}{2}\right)(x)
 \right\|_{\rm op}<\infty.
$$
Since $\Ric^\sharp=-(n-1)I$, it follows that
\begin{equation}\label{eq:K}
 K_t=-\frac{N_t}{1-t}+R_t,
 \qquad R_t=R_t^*,\quad \|R_t\|_{\rm op}\le B_n,
\end{equation}
for some deterministic constant $B_n\ge0$. Furthermore,
$0\le r\coth r-1\le r$ for $r>0$, whence
\begin{equation}\label{eq:N-bounds}
 0\le M_t\le(Q-1)I,\qquad I\le N_t\le QI.
\end{equation}
Let $\Psi$ solve
$$
 \Psi'(t)=K_t\Psi(t),\qquad \Psi(0)=I.
$$
For every $T<1$ and {$\nu_o$-almost every path}, the coefficients
are bounded on $[0,T]$, and $\Psi(t)$ is invertible for
$t\in[0,T]$. For {each such path $\gamma$ and each} bounded $\varphi\in L^2([0,1];\mathbb R^n)$
supported in $[0,T]$, define {$A=A(\gamma)$ by}
\begin{equation}\label{eq:A-definition}
 (A\varphi)(t)=\varphi(t)
  +(\Psi(t)^*)^{-1}\int_t^1\Psi(u)^*K_u\varphi(u)\,du.
\end{equation}
{Aida} \cite[(3.23)--(3.30), Lemma~3.10(2)]{Aida}
gives the bounded extension of $A$ to $L^2([0,1];\mathbb R^n)$,
the preliminary bound $\|A\|_{\rm op}\le C_nQ$, and the
Clark--Ocone--Haussmann representation
\begin{equation}\label{eq:COH-sec2}
 F-\nu_o(F)=\int_0^1
 \left\langle
   \EE_{\nu_o}[(A(D_{\cdot}F))(t)\mid\mathcal F_t],dW_t
 \right\rangle,
 \qquad F\in{\cD}.
\end{equation}
Here conditional expectations of processes are understood as
predictable projections with respect to $dt\,d\nu_o$.
{For bounded $F\in\cD$, applying \eqref{eq:COH-sec2} to $F^2$
and arguing as in \cite[proof of Theorem~3.3(2)]{Aida2000}, we obtain}
\begin{equation}\label{eq:entropy-A}
 \Ent_{\nu_o}(F^2)\le2\nu_o\!\left(\|A(D_{\cdot}F)\|_{L^2([0,1])}^2\right).
\end{equation}
We improve the estimate of $A$ rather than apply the preliminary
bound $\|A\|_{\rm op}\le C_nQ$.
\begin{lemma}\label{lem:operator}
For $\nu_o$-almost every path and all $\varphi\in L^2([0,1];\mathbb R^n)$,
\begin{equation}\label{eq:operator}
 \lVert A\varphi\rVert_{L^2([0,1])}^2\le e^{3B_n}\big((Q+1)/2+B_n\big)\lVert \varphi\rVert_{L^2([0,1])}^2 .
\end{equation}
\end{lemma}
\begin{proof}
Fix a path on which \eqref{eq:K} holds for $0\le t<1$
and $A$ has the extension described above. Let $\varphi$
be bounded and vanish on $[T,1]$ for some $0<T<1$.
Put $a=A\varphi$, $y=a-\varphi$ and $\delta=1-t$.
Both $a$ and $y$ vanish on $[T,1]$, and the integral
term $y$ is absolutely continuous on $[0,T]$.
The symmetry of $K_t$ gives
$((\Psi^*)^{-1})'=-K_t(\Psi^*)^{-1}$. Thus
$$
 y'=-K_ty-K_t\varphi=\left(\frac{I+M_t}{\delta}-R_t\right)a
 \quad\text{a.e. on }[0,T].
$$
To cancel the singular factor in $y'$, we differentiate
$\delta w|y|^2$. We choose $w(t)=e^{3B_nt}$ so that
the $|y|^2$-term in our bound for $2\langle y,R_ta\rangle$
can be absorbed. Indeed,
$$
 \begin{aligned}
 w^{-1}(\delta w|y|^2)'&=2\langle y,(I+M_t)a\rangle-|y|^2\\
 &\quad+\delta(3B_n|y|^2-2\langle y,R_t a\rangle).
 \end{aligned}
$$
Using $y=a-\varphi$ and completing the square, we obtain
$$
 \begin{aligned}
  2\langle y,(I+M_t)a\rangle-|y|^2
   &=|a|^2-|\varphi|^2+2\langle y,M_t a\rangle\\
   &=|a|^2-|\varphi|^2-\tfrac12\langle\varphi,M_t\varphi\rangle\\
   &\quad+2\langle a-\varphi/2,M_t(a-\varphi/2)\rangle\\
   &\ge |a|^2-\tfrac{Q+1}{2}|\varphi|^2,
 \end{aligned}
$$
where $M_t\ge0$ makes the completed square nonnegative and
$M_t\le(Q-1)I$ bounds the negative term from below.
For the term containing $R_t$ we have
$$
 2\langle y,R_ta\rangle\le 2B_n|y|(|y|+|\varphi|)
 \le3B_n|y|^2+B_n|\varphi|^2 .
$$
Since $0<\delta\le1$, the two estimates give
$$
 w^{-1}(\delta w|y|^2)'\ge
 |a|^2-\big((Q+1)/2+B_n\big)|\varphi|^2 .
$$
Multiplying by the positive weight $w$, integrating from $0$
to $T$, and using $y(T)=0$ and $w(0)=1$, we obtain
$$
\begin{aligned}
 \int_0^T w|a|^2\,dt
 -\left(\frac{Q+1}{2}+B_n\right)\int_0^T w|\varphi|^2\,dt
 &\le \big[(1-t)w(t)|y(t)|^2\big]_0^T\\
 &=-|y(0)|^2\le0 .
\end{aligned}
$$
Now $1\le w\le e^{3B_n}$ and $a,\varphi$ vanish after
$T$. This proves
\eqref{eq:operator} for these inputs, with a bound independent
of $T$. They are dense in $L^2([0,1];\mathbb R^n)$, so the estimate holds
for the bounded extension $A$ on all of $L^2([0,1];\mathbb R^n)$.
\end{proof}
\Needspace{7\baselineskip}
\begin{proposition}\label{prop:weighted}
There exists $C_n>0$, depending only on $n$, such that
\begin{equation}\label{eq:weighted}
 \Ent_{\nu_o}(F^2)\le C_n\nu_o(Q{\|DF\|_{\H}^2}),
 \qquad F\in{\cD\cap L^\infty(\nu_o)}.
\end{equation}
\end{proposition}
\begin{proof}
The conclusion follows from \eqref{eq:entropy-A} and \eqref{eq:operator}.
\end{proof}

\subsection{The weak logarithmic Sobolev inequality}
\label{sec:remove}
\begin{theorem}\label{thm:main}
There exist constants $s_n\in(0,1)$ and $C_n<\infty$,
depending only on $n$, such that for every $0<s<s_n$
and every real-valued $F\in\cD\cap L^\infty(\nu_o)$,
\begin{equation}\label{eq:weak}
 \Ent_{\nu_o}(F^2)\le C_n\sqrt{\log(1/s)}\,\cE(F)
                       +s\|F\|_\infty^2 .
\end{equation}
\end{theorem}
\begin{proof}
Take $u=\sqrt{CQ}$ with $C{=C_n}$ as in
Proposition~\ref{prop:weighted}. Then \eqref{eq:weighted}
is precisely (2.6) of Chen, Li and Wu \cite{CLW}.
Aida's estimate \cite[Lemma~2.2(2), Remark~2.4(1)]{Aida2000},
applied to the constant path at $o$, gives $Q\in\cD$ and
$\|DQ\|_{\mathbb H}\le1$ almost surely. Thus $u\in\cD$ and
$$
 \|Du\|_{\mathbb H}=\frac{\sqrt C}{2\sqrt Q}\|DQ\|_{\mathbb H}
 \le\frac{\sqrt C}{2}.
$$
{By \eqref{eq:tail}, for $r\ge\sqrt{C R_n}$,}
$$
 \nu_o(u>r)=\nu_o(Q>r^2/C)\le e^{-\alpha_n r^4/C^2}.
$$
Choose $0<2c<\alpha_n/C^2$ and then $K$ sufficiently
large, both depending only on $n$. The decreasing function
$m(r)=Ke^{-cr^4}$ satisfies $\nu_o(u>r)<m(r)^2$ for
all $r>0$, and
$m(r)=o(r^{-2})$ as $r\to\infty$.
For sufficiently small $s>0$, let $r_s$ be the larger
solution of $s=r_s^2m(r_s)${.} By Chen, Li and Wu
\cite[Lemma~2.3(2), pp.~1430--1432]{CLW}, the weak logarithmic Sobolev
inequality holds with an energy coefficient at most
$C_n r_s^2$. Since $r_s\to\infty$ as $s\downarrow0$,
$$
 \log(1/s)=cr_s^4-2\log r_s-\log K\sim cr_s^4 .
$$
Thus $r_s^2\le C_n\sqrt{\log(1/s)}$ for all sufficiently
small $s>0$, with the threshold depending only~on~$n$.
\end{proof}

\section{Sharpness of the Weak Inequality}\label{sec:negative}
We next prove that the order of the coefficient in \eqref{eq:weak}
cannot be improved. For $0<s<s_n$, define $\beta_{\infty,*}(s)$ to
be the infimum of all $b\ge0$ such that
$$
 \Ent_{\nu_o}(F^2)\le b\,\cE(F,F)+s\|F\|_\infty^2
 \qquad\text{for every real-valued }F\in\cD\cap L^\infty({\nu_o}).
$$
Theorem~\ref{thm:main} shows that the set of such $b$ is nonempty.
It is an intersection of closed half-lines and is therefore closed;
in particular, the infimum is attained.

We write $a\asymp b$ if $cb\le a\le Cb$ for some positive
constants $c,C$, and $a=O(b)$ if $|a|\le Cb$ for some $C>0$.
The subscripts indicate the dependence of the constants.

\Needspace{11\baselineskip}
\begin{theorem}\label{thm:sharp}
There exist constants $c_n,C_n>0$ and $s_n'\in(0,s_n]$,
depending only on $n$, such that for every $0<s<s_n'$,
\begin{equation}\label{eq:rate}
 c_n\sqrt{\log(1/s)}\le\beta_{\infty,*}(s)
 \le C_n\sqrt{\log(1/s)}.
\end{equation}
For each sufficiently small $s$, the lower bound is witnessed by
a product of three nonnegative {one-point cylinder functions with
smooth compactly supported spatial factors.} Consequently, the standard logarithmic Sobolev
inequality fails for this Brownian bridge measure.
\end{theorem}

\subsection{Functions of three observations}\label{sec:energy}

Let $L>2$ be a real number {and put $\tau=1/L$.} Consider {products}
of the form
$$
 F_L=\prod_{j=1}^3 f_{j,L}(X_{t_j}),\qquad
 0\le f_{j,L}\in C_c^\infty(\HH^n),\quad 0<t_1<t_2<t_3<1 ,
$$
where the times
{are given by}
\begin{equation}\label{time-sym}
 t_1=\tfrac12-{\tau},\qquad t_2=\tfrac12,\qquad t_3=\tfrac12+{\tau}.
\end{equation}
In this {section}, {\bf our goal} is to show that, for every sufficiently
large $L$, one can construct such a product satisfying
\begin{equation}\label{eq:goal}
 {\nu_o}(F_L^2)=1,\quad \cE(F_L)\le C_n L,\quad
 \Ent_{\nu_o}(F_L^2)\ge L^2/4,\quad \|F_L\|_\infty^2\le e^{L^2}.
\end{equation}

{Let}
\begin{equation}\label{Product-cyl}F(\gamma)={\prod^3_{i=1}}f_i(\gamma_{t_i}), \quad \gamma\in L_o(\HH^n) \end{equation} {where $f_i\in C_c^\infty(\HH^n)$, $i=1,2,3$,}
and set
$$
 \xi_j=\left(\prod_{k\ne j}f_{k}(\gamma_{t_k})\right)
           U_{t_j}^{-1}\nabla_{\HH^n} f_{j}(\gamma_{t_j}),\qquad j=1,2,3, \quad {\nu_o\text{-a.s.}}.
$$

\begin{lemma}\label{lem:middle}
For the above function $F$ with the form \eqref{Product-cyl}, we have
\begin{equation}\label{eq:middle}
 \|DF\|_{\H}^2\le\tfrac12\left|\sum_{j=1}^3 \xi_j\right|^2
                  +{2\tau}(|\xi_1|^2+|\xi_3|^2).
\end{equation}
\end{lemma}

\begin{proof}By \eqref{eq:timekernel}, we know that
$$
 \|DF\|_{\H}^2
 =\sum_{i,j=1}^3 g(t_i,t_j)\langle\xi_i,\xi_j\rangle_{\mathbb R^n}.
$$
By using \eqref{time-sym} and the Green function $g$, we have
$$
 \begin{aligned}[b]
 \|DF\|_{\H}^2
 &=\left|\tfrac12\sum_{j=1}^3\xi_j-\tau(\xi_1+\xi_3)\right|^2
   +2\tau t_1(|\xi_1|^2+|\xi_3|^2)\\
 &\le\tfrac12\left|\sum_{j=1}^3\xi_j\right|^2+2\tau^2|\xi_1+\xi_3|^2
   +2\tau t_1(|\xi_1|^2+|\xi_3|^2)\\
 &\le\tfrac12\left|\sum_{j=1}^3\xi_j\right|^2
   +\tau(1+2\tau)(|\xi_1|^2+|\xi_3|^2)
   \\
 &\le\tfrac12\left|\sum_{j=1}^3\xi_j\right|^2
   +2\tau(|\xi_1|^2+|\xi_3|^2).
 \end{aligned}\eqno\hbox{\qedhere}
$$
\end{proof}

\subsection{Construction of the cylindrical function}\label{sec:heights}
We construct $F_L$ in \eqref{eq:goal} in three steps. We first isolate the
contribution of the two outer heat kernels to the joint density. We then
choose a phase whose gradients cancel along a reference path and finally
localize and normalize the resulting exponential.

\medskip
\Needspace{5\baselineskip}
\noindent\textbf{Step 1. Rescaling and the joint density.}
{ Fix $L\in[4,\infty)$.}
We use the upper half-space~model
$$
 \HH^n=\{(x,y)\in\RR^{n-1}\times\RR:y>0\},
 \qquad g=y^{-2}(|dx|^2+dy^2),\qquad o=(0,1).
$$
{ Set
$$
 \delta_L:\HH^n\to \HH^n,\quad z\mapsto e^{L/2}z,\qquad
 o_L:=\delta_L(o),\qquad \rho(o,o_L)=L/2.
$$
Since $\delta_L^*g=g$, the map
$D_L:L_o(\HH^n)\to L_{o_L}(\HH^n),\ \gamma\mapsto\delta_L\circ\gamma$
satisfies $(D_L)_\#\nu_o=\nu_{o_L}$. Put
$$
\begin{aligned}
 Y_u(\gamma)&:=\delta_L(\gamma_{t_1+\tau u}),
   &&(u,\gamma)\in[0,2]\times L_o(\HH^n),\\
 Z_j(\gamma)&:=Y_{j-1}(\gamma), &&j\in\{1,2,3\},\\
 \mathbf Z&:=(Z_1,Z_2,Z_3):L_o(\HH^n)\to (\HH^n)^3 .
\end{aligned}
$$}
{ For $z=(x,y)\in \HH^n$, let $E(z)\in O_z(\HH^n):=\pi^{-1}(\{z\})$ be given by
$$
 E(z)e_\alpha=y\partial_{x^\alpha}|_z\quad(1\le\alpha<n),
 \qquad E(z)e_n=y\partial_y|_z,
$$
where $(e_k)_{k=1}^n$ is the standard basis of $\RR^n$.
Let {$E_j(z)=E(z)e_j$, and let}
$V_u\in O_{Y_u}(\HH^n)$, $u\in[0,2]$, be the stochastic parallel
frame along $Y$ with $V_0=E(Z_1)$. For~$f\in C_c^\infty((\HH^n)^3)$,~set
$$
 F=f\circ\mathbf Z,\qquad v_j:=V_{j-1}^{-1}\nabla_j f(\mathbf Z)\in\RR^n,
 \quad j=1,2,3{.}
$$}
{By the invariance of parallel translation under isometries, we have {$\nu_o$-a.s.}
\postdisplaypenalty=10000
$$
 R:=V_0^{-1}(d\delta_L)_{X_{t_1}}U_{t_1}=V_u^{-1}(d\delta_L)_{X_{t_1+\tau u}}U_{t_1+\tau u},
$$}
where $0\le u\le2$ and $R$ is orthogonal. In particular, if
$f(\mathbf z)=\prod_{j=1}^3 f_j(z_j)$, then by the chain rule
$v_j=R\xi_j$, where $\xi_j$ is defined in Section~\ref{sec:energy}
with $f_j$ replaced by $f_j\circ\delta_L$. Thus we can apply
Lemma~\ref{lem:middle} with $v_j$ in place of $\xi_j$.
{ Since $1-t_3=t_1$ and $p_1(o_L,o_L)=p_1(o,o)$,
$$
 \mathbf Z_\#\nu_o=q_L\,\vol^{\otimes3},\qquad q_L:(\HH^n)^3\to(0,\infty),
$$
where, for $\mathbf z=(z_1,z_2,z_3)\in (\HH^n)^3$,}
\begin{equation}\label{eq:rho}
 q_L(\mathbf z)=
 \frac{p_{t_1}(o_L,z_1)\,p_\tau(z_1,z_2)\,p_\tau(z_2,z_3)\,
 p_{t_1}(z_3,o_L)}{p_1(o,o)} .
\end{equation}
{ Write $B:\HH^n\to\RR,\ (x,y)\mapsto\log y$, and use the radial notation
$$
 p_t(z,w)=p_t(\rho(z,w)),\qquad (t,z,w)\in(0,\infty)\times (\HH^n)^2.
$$
By \cite[Lemma~3.9(2), (3.19)]{Aida}, for $(t,r)\in(0,1]\times[0,\infty)$,}
$$
 \left|\partial_r\log p_t(r)+r/t\right|\le C_n .
$$
At $r=0$ the radial derivative vanishes. Integration from $b$
to $r$ gives
$$
 \log\frac{p_t(r)}{p_t(b)}
 =-\frac{r^2-b^2}{2t}+O_n(|r-b|),\qquad r,b\ge0 .
$$

{ Let $K\subset \HH^n$ be compact and set $r_L:\HH^n\to[0,\infty),\
 z\mapsto\rho(o_L,z)$. For $z=(x,y)\in K$,}
$$
 \cosh r_L(z)=\frac{e^L+|x|^2+y^2}{2e^{L/2}y}.
$$
Using $\arcosh w=\log(2w)+O(w^{-2})$ as $w\to\infty$, we obtain
$r_L(z)=L/2-B(z)+O_K(e^{-L})$ uniformly on $K$.
Since $B$ is bounded on $K$ and $1/(2t_1)=1+O(L^{-1})$,
the preceding estimate with $b=L/2$ yields
$$
 \log\frac{p_{t_1}(o_L,z)}{p_{t_1}(L/2)}
 =-\frac{r_L(z)^2-L^2/4}{2t_1}+O_{n,K}(1)
 =LB(z)+O_{n,K}(1).
$$

{ For $L\ge4$, $t_1\in[1/4,1/2)$, whence $p_{t_1}(0)\asymp_n1$.}
Taking $r=L/2$ and $b=0$ in the radial estimate yields $2\log p_{t_1}(L/2)=-L^2/(4t_1)+O_n(L)$.
Since $t_1=1/2-1/L$, we have
\begin{equation}\label{eq:outer}
 \begin{aligned}
 p_{t_1}(o_L,z)e^{-LB(z)}&\asymp_{n,K}p_{t_1}(L/2)
       \quad\text{uniformly for }z\in K,\\
 2\log p_{t_1}(L/2)&=-L^2/2+O_n(L).
 \end{aligned}
\end{equation}

By \eqref{eq:rho} and \eqref{eq:outer}, for $\mathbf z\in K^3$,
$$
 e^{-L(B(z_1)+B(z_3))}q_L(\mathbf z)
 \asymp_{n,K}\frac{p_{t_1}(L/2)^2}{p_1(o,o)}
 p_\tau(z_1,z_2)p_\tau(z_2,z_3).
$$

\medskip
\Needspace{7\baselineskip}
\noindent\textbf{Step 2. Cancellation of transported gradients.}
Let $e'_1=(1,0,\ldots,0)\in\RR^{n-1}$~and~put
$$
 \bar z_j=(2(j-2)e'_1,1),\quad j=1,2,3,\qquad
 K=\bigcup_{j=1}^3\overline B(\bar z_j,1/4).
$$
Then
$\rho(\bar z_i,\bar z_{i+1})=\ell:=\arcosh 3$, $i=1,2$.

\begin{figure}[htbp]
\centering
\begin{tikzpicture}[x=2.1cm,y=2.1cm,>=stealth,font=\small]
 \draw[thin,densely dashed,gray] (-2.15,1)--(2.15,1);
 \draw[semithick] (-2,1) arc (135:45:1.414214);
 \draw[semithick] (2,1) arc (45:135:1.414214);
 \draw[semithick,->] (-2,1) arc (135:87:1.414214);
 \draw[semithick,->] (2,1) arc (45:93:1.414214);
 \node[above] at (-1,1.46) {$-\pi/2$};
 \node[above] at (1,1.46) {$+\pi/2$};
 \draw[->,thick] (-2,1)--(-2,1.76) node[left] {$E_n$};
 \draw[->,thick] (2,1)--(2,1.76) node[right] {$E_n$};
 \draw[->,thick] (0,1)--(.76,1) node[below] {$E_1$};
 \draw[->,thick] (0,1)--(-.76,1) node[below] {$-E_1$};
 \foreach \x/\j in {-2/1,0/2,2/3}
   \fill (\x,1) circle (1.35pt) node[below=3pt] {$\bar z_{\j}$};
\end{tikzpicture}
\caption{Parallel transport of $E_n$ from $\bar z_1$ and $\bar z_3$
to $\bar z_2$ gives $E_1$ and $-E_1$, respectively.}
\label{fig:turn}
\end{figure}
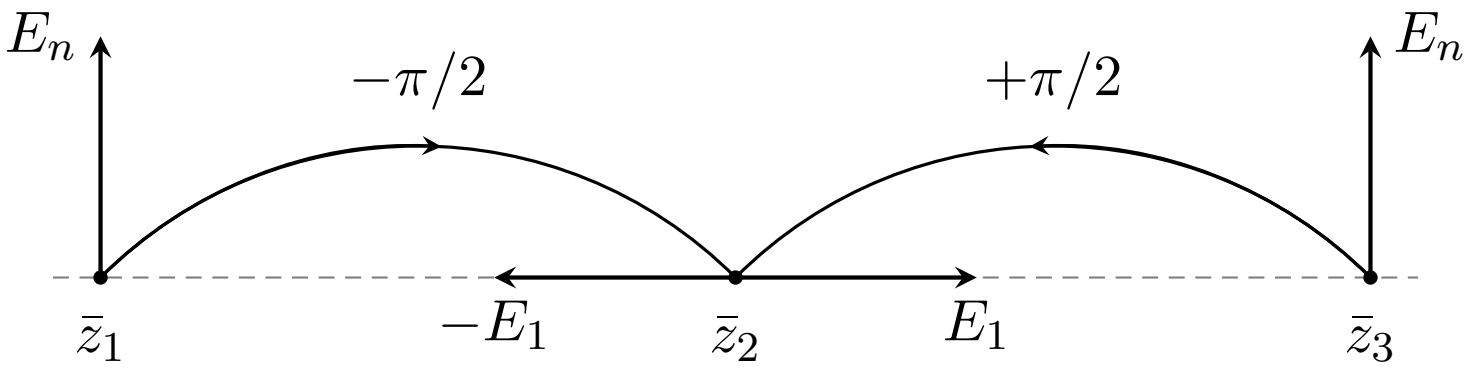

Let $P_{zw}:T_z\HH^n\to T_w\HH^n$ denote geodesic parallel transport, $z,w\in \HH^n$.
In the totally geodesic $(x^1,y)$-plane, the arc from $\bar z_1$ to
$\bar z_2$ has endpoint unit tangents $(1,\pm1)/\sqrt2$, respectively,
in the frame $(E_1,E_n)$. Since its tangent is parallel {and parallel transport preserves orientation},
$P_{\bar z_1\bar z_2}$ acts on this plane by rotation through $-\pi/2$.
Thus, by reflection (Figure~\ref{fig:turn}),
$$
 P_{\bar z_1\bar z_2}E_n(\bar z_1)=E_1(\bar z_2),\qquad
 P_{\bar z_3\bar z_2}E_n(\bar z_3)=-E_1(\bar z_2).
$$

{ For $i=1,2$, choose $\varphi_i\in\operatorname{Isom}(\HH^n)$ such that
$$
 \varphi_i(\bar z_i)=o,\qquad \varphi_i(\bar z_{i+1})=(0,e^\ell).
$$
Define $B_i=B\circ\varphi_i:\HH^n\to\RR$ and
$$
 c_i:[0,1]\to \HH^n,\qquad c_i(s)=\varphi_i^{-1}(0,e^{\ell s}).
$$
Since $\nabla_{\HH^n} B=E_n$ and $\Delta B=-(n-1)$,
$$
 |\nabla_{\HH^n} B_i|=1,\quad \Delta B_i=-(n-1)\quad\text{on }\HH^n,
 \qquad \dot c_i(s)=\ell\nabla_{\HH^n} B_i(c_i(s)),\quad 0<s<1 .
$$\par}

{ For $\mathbf z=(z_1,z_2,z_3)\in (\HH^n)^3$, define $\Phi:(\HH^n)^3\to\RR$ by}
\begin{equation}\label{eq:phase}
 \begin{aligned}
 \Phi(\mathbf z)&=-B(z_1)-B(z_3)
       +\ell\sum_{i=1}^2\big(B_i(z_{i+1})-B_i(z_i)\big)\\
 &=\sum_{j=1}^3\phi_j(z_j),
 \end{aligned}
\end{equation}
{ where $\phi_j\in C^\infty(\HH^n)$, $1\le j\le3$, are given by
$$
 \phi_1=-B-\ell B_1,\qquad \phi_2=\ell(B_1-B_2),\qquad \phi_3=\ell B_2-B.
$$\par}

{ Define $\bar Y:[0,2]\to \HH^n$ and $\bar V_u\in O_{\bar Y_u}(\HH^n)$ by
$$
 \bar Y_{i-1+s}=c_i(s),\quad
 \bar V_{i-1+s}=P_{\bar z_i c_i(s)}\bar V_{i-1},
 \quad s\in[0,1],\quad i=1,2,\qquad \bar V_0=E(\bar z_1).
$$
By parallelism of $\dot c_i$, for $i=1,2$,}
$$
 \bar V_{i-1}^{-1}\nabla_{\HH^n} B_i(\bar z_i)
 =\bar V_i^{-1}\nabla_{\HH^n} B_i(\bar z_{i+1}) .
$$
Hence, by \eqref{eq:phase} and $\nabla_{\HH^n} B=E_n$,
\begin{equation}\label{eq:cancel}
 \begin{aligned}
 &\sum_{j=1}^3\bar V_{j-1}^{-1}\nabla_{\HH^n}\phi_j(\bar z_j)\\
 &\quad=-\bar V_1^{-1}\big(P_{\bar z_1\bar z_2}E_n(\bar z_1)
                      +P_{\bar z_3\bar z_2}E_n(\bar z_3)\big)=0 .
 \end{aligned}
\end{equation}

\medskip
\Needspace{6\baselineskip}
\noindent\textbf{Step 3. Definition of the test function.}
We localize each $Z_j$ near $\bar z_j$ on the scale $h=L^{-1/2}$.
To measure the deviation from \eqref{eq:cancel} along the random path $Y$, set
$$
 \mathscr D=\left|\sum_{j=1}^3V_{j-1}^{-1}\nabla_{\HH^n}\phi_j(Z_j)\right|^2,
 \qquad \mathcal B_b=\bigcap_{j=1}^3\{{\rho}(Z_j,\bar z_j)\le bh\},\quad b>0.
$$
Take $\eta\in C^\infty([0,\infty))$ such that $0\le\eta\le1$,
$\eta|_{[0,1]}=1$ and $\eta|_{[4,\infty)}=0$.
{ For $a\in[1,\infty)$, define $\chi:(\HH^n)^3\to[0,1]$ and $G:L_o(\HH^n)\to[0,\infty)$ by}
$$
 \chi(\mathbf z)=\prod_{j=1}^3
 \eta\!\left(\frac{{\rho}(z_j,\bar z_j)^2}{a^2h^2}\right),\qquad
 G=\chi(\mathbf Z)e^{L\Phi(\mathbf Z)/2}.
$$

By \eqref{eq:phase}, $G=\prod_{j=1}^3 g_{j,L}(Z_j)$, where
$$
 g_{j,L}(z):=\eta\!\left(\frac{{\rho}(z,\bar z_j)^2}{a^2h^2}\right)
{  e^{L\phi_j(z)/2},\quad z\in \HH^n,\quad j=1,2,3.}
$$
The squared distance is smooth on $\HH^n\times \HH^n$, and closed metric
balls are compact. Hence $g_{j,L}\in C_c^\infty(\HH^n)$ for $1\le j\le3$.
Since
$\ind_{\mathcal B_a}\le\chi(\mathbf Z)\le\ind_{\mathcal B_{2a}}$
and $q_L$ in \eqref{eq:rho} is strictly positive, we have
$0<\nu_o(G^2)<\infty$. Let
$$
 F_L=\frac{G}{\sqrt{\nu_o(G^2)}}.
$$
Then $\nu_o(F_L^2)=1$ and $F_L$ is of the form \eqref{Product-cyl}
with $f_1=(g_{1,L}\circ\delta_L)/\sqrt{\nu_o(G^2)}$ and
$f_j=g_{j,L}\circ\delta_L$, $j=2,3$.
{ Below, $(\chi,\Phi,\nabla_j\chi)$ evaluated on paths stands for
$(\chi(\mathbf Z),\Phi(\mathbf Z),\nabla_j\chi(\mathbf Z))$.}

\Needspace{9\baselineskip}
\begin{lemma}\label{lem:energy}
There exists a constant $C_n>0$ such
that for every $a\ge1$ and $L\ge4$, the following inequality holds
$\nu_o$-a.s.
\begin{equation}\label{eq:energy}
 {\|DG\|_{\H}^2}\le C_n L\,\ind_{\mathcal B_{2a}}e^{L\Phi}(1+L\mathscr D).
\end{equation}
\end{lemma}

\begin{proof}[Proof]
{ For $\mathbf z\in (\HH^n)^3$ and $j=1,2,3$,
$\nabla_j\chi(\mathbf z)=0$ if $\rho(z_j,\bar z_j)\notin(ah,2ah)$.
For $ah<\rho(z_j,\bar z_j)<2ah$,}
$$
 |\nabla_j\chi|\le\|\eta'\|_\infty\frac{2{\rho}(z_j,\bar z_j)}{a^2h^2}
 \le \frac{4\|\eta'\|_\infty}{ah}.
$$
For $G$ the vectors in Lemma~\ref{lem:middle} are
$$
 v_j=e^{L\Phi/2}V_{j-1}^{-1}
      \left(\nabla_j\chi+\tfrac L2\chi\nabla_{\HH^n}\phi_j(Z_j)\right).
$$
On $\mathcal B_{2a}$, using $|\nabla_{\HH^n}\phi_j|\le 1+2\ell$,
we have
$$
 \begin{aligned}
 e^{-L\Phi}\left|\sum_j v_j\right|^2
 &\le 6\sum_j|\nabla_j\chi|^2+\tfrac12 L^2\chi^2\mathscr D,\\
 e^{-L\Phi}(|v_1|^2+|v_3|^2)&\le C_n(h^{-2}+L^2).
 \end{aligned}
$$
On $\mathcal B_{2a}^c$, both $\chi$ and all its first derivatives
vanish. Applying \eqref{eq:middle} with $v_j=R\xi_j$ and using
$a\ge1$, $\chi\le1$ and $\tau=L^{-1}$, we obtain
$$
 \begin{aligned}
 {\|DG\|_{\H}^2}
 &\le \tfrac12\left|\sum_{j=1}^3v_j\right|^2
       +2\tau(|v_1|^2+|v_3|^2)\\
 &\le C_n\ind_{\mathcal B_{2a}}e^{L\Phi}
       \bigl(h^{-2}+\tau L^2+L^2\mathscr D\bigr).
 \end{aligned}
$$
Since $h^{-2}=\tau L^2=L$, this proves \eqref{eq:energy}.
\end{proof}

\subsection{A change of measure and estimates for the test function}\label{sec:change}
{ Let $\Omega=C([0,1];\HH^n)$, $X_t(\omega)=\omega(t)$ and
$\mathcal F_t=\sigma(X_s:0\le s\le t)$, $t\in[0,1]$.
For $z\in \HH^n$, let $\mathbb P_z$ be Wiener measure on $\Omega$
with $\mathbb P_z(X_0=z)=1$. Under $\mathbb P_z$ put
$$
 Y_u=X_{\tau u},\quad \mathcal G_u=\mathcal F_{\tau u}\quad(0\le u\le2),
 \qquad Z_j=Y_{j-1}\quad(1\le j\le3).
$$
Let $V$ be the stochastic parallel frame along $Y$ with $V_0=E(z)$.
Under $\nu_o$ we retain the definitions of $Y,V$ in Section~\ref{sec:heights}.
In either case set}
$$
 b_i:=B_i(Z_{i+1})-B_i(Z_i)\quad(i=1,2),\qquad
{  k_L(w):=p_{t_1}(o_L,w)e^{-LB(w)},\quad w\in \HH^n.}
$$
{ Set $\mathcal S=\{(y,v)\in C([0,2];\HH^n\times O(\HH^n)):\pi\circ v=y\}$.
For every Borel map \mbox{$J:\mathcal S\to[0,\infty]$ satisfying}
$$
 J(y,v)=0\quad\text{if}\quad
 \max_{1\le j\le3}\rho(y(j-1),\bar z_j)>2ah,
$$
we write $J=J(Y,V)$ and obtain}
$$
 \nu_o[e^{L\Phi}J]
 =\frac{1}{p_1(o,o)}\int_{\HH^n} k_L(z)\,
 \EE_{\mathbb P_z}\!\left[k_L(Z_3)e^{L\ell(b_1+b_2)}J\right]d\vol(z).
$$
{ Indeed, {by \cite[p.~1425, after (2.1)]{CLW}, since $t_3<1$,}
$$
 {\frac{d(\nu_{o_L}|_{\mathcal F_{t_3}})}{d(\mathbb P_{o_L}|_{\mathcal F_{t_3}})}}
 =\frac{p_{t_1}(X_{t_3},o_L)}{p_1(o,o)}>0 .
$$
Thus the same version of parallel translation applies under both laws.
The identity follows from \eqref{eq:phase}, symmetry of $p_t${,}
the Markov property at $t_1$ {and uniqueness of the horizontal lift
\cite[Theorem~2.3.5]{Hsu}}.}

If $a\ge1$ and $2ah\le1/4$, then $Z_1,Z_3\in K$ on
$\{J>0\}$. Hence by \eqref{eq:outer}, $k_L(Z_j)\asymp_n
p_{t_1}(L/2)$ on $\{J>0\}$, $j=1,3$.
On $\mathcal F_{2\tau}$ define
\begin{equation}\label{eq:tilt}
 \frac{d\mathbb Q_z}{d\mathbb P_z}
 =\exp\left\{L\ell\sum_{i=1}^2 b_i-L\ell^2+(n-1)\ell\right\}.
\end{equation}

\Needspace{12\baselineskip}
\begin{lemma}\label{lem:transport}
{ For $(L,z)\in(2,\infty)\times \HH^n$, \eqref{eq:tilt} defines a probability
measure on $(\Omega,\mathcal G_2)$, with $\tau=L^{-1}$.
For $(L,z)\in(2,\infty)\times\overline B(\bar z_1,1/4)$,}
\begin{equation}\label{eq:joint}
 \begin{aligned}
 &\sup_{0\le u\le2}\EE_{\mathbb Q_z}
 \left[(1\wedge {\rho}(Y_u,\bar Y_u)^2)
       +\|V_u-P_{\bar Y_uY_u}\bar V_u\|_{\rm op}^2\right]\\
 &\hspace{38mm}\le C_n\big({\rho}(z,\bar z_1)^2+\tau\big).
 \end{aligned}
\end{equation}
{ Here $V_u,P_{\bar Y_uY_u}\bar V_u\in O_{Y_u}(\HH^n)$, $u\in[0,2]$.}
\end{lemma}

The proof of Lemma~\ref{lem:transport} will be given in
Section~\ref{sec:transport}. By \eqref{eq:tilt} and the above estimates
of $k_L$, for any $J$ as above and $2ah\le1/4$, we have
\begin{equation}\label{eq:weight}
 \begin{aligned}
 {\nu_o}[e^{L\Phi}J]&\asymp_n C_L\int_{\HH^n}\EE_{\mathbb Q_z}J\,d\vol(z),\\
 C_L&=\frac{p_{t_1}(L/2)^2}{p_1(o,o)}
               e^{L\ell^2-(n-1)\ell}.
 \end{aligned}
\end{equation}

{ We claim that for some $a=a(n)\ge1$ and all $L\ge64a^2$,}
\begin{equation}\label{eq:mass}
 c_n C_L h^n\le \nu_o(G^2)
 \le{\nu_o}[\ind_{\mathcal B_{2a}} e^{L\Phi}(1+L\mathscr D)]
 \le C_n C_L h^n .
\end{equation}
The middle inequality follows from $G^2=\chi^2e^{L\Phi}$,
$\chi^2\le\ind_{\mathcal B_{2a}}$ and $\mathscr D\ge0$.

To prove the first inequality, suppose that ${\rho}(z,\bar z_1)\le h$. Then $Z_1=z$ almost surely under
$\mathbb Q_z$. For $2ah\le1/4$, the union bound and Markov's
inequality, followed by \eqref{eq:joint} at $u=1,2$ and
$h^2=\tau$, yield
$$
 \mathbb Q_z(\mathcal B_a^c)
 \le \frac{\sum_{j=2}^3\EE_{\mathbb Q_z}
                  [1\wedge {\rho}(Z_j,\bar z_j)^2]}{a^2h^2}
 \le \frac{C_n}{a^2}.
$$
{ Fix $a\ge\max\{1,\sqrt{2C_n}\}$ depending only on $n$. Then $L\ge64a^2$ implies $2ah\le1/4$. Applying \eqref{eq:weight} to}
$J=\chi^2\ge\ind_{\mathcal B_a}$ gives
$$
 \begin{aligned}
 {\nu_o(G^2)}
 &\ge c_n C_L\int_{\overline B(\bar z_1,h)}
          \mathbb Q_z(\mathcal B_a)\,d\vol(z)\\
 &\ge \tfrac12 c_n C_L\vol(\overline B(\bar z_1,h))
 \ge c_n C_L h^n.
 \end{aligned}
$$

To prove the last inequality in \eqref{eq:mass}, let $J=\ind_{\mathcal B_{2a}}(1+L\mathscr D)$.
{ Since $\mathbb Q_z(Z_1=z)=1$,
$$
 \EE_{\mathbb Q_z}J=0,\qquad z\in \HH^n\setminus\overline B(\bar z_1,2ah).
$$\par}

{ Set $g_j(y)=\nabla_{\HH^n}\phi_j(y)\in T_y\HH^n$, $y\in \HH^n$, $1\le j\le3$.
For $y,\bar y\in \HH^n$, $V\in O_y(\HH^n)$, $\bar V\in O_{\bar y}(\HH^n)$,
put $P=P_{\bar y y}$.}
The identities $V^{-1}=V^*$ and $(P\bar V)^*P=\bar V^{-1}$
give
$$
 \begin{aligned}
 |V^{-1}g_j(y)-\bar V^{-1}g_j(\bar y)|
 &\le |g_j(y)-Pg_j(\bar y)|\\
 &\quad+\|V-P\bar V\|_{\rm op}\,|g_j(\bar y)|.
 \end{aligned}
$$
For $\bar y=\bar z_j$, integration of the covariant derivative
of $g_j$ along the minimizing geodesic~gives
$$
 |g_j(y)-P_{\bar z_j y}g_j(\bar z_j)|
 \le C_n\bigl(1\wedge {\rho}(y,\bar z_j)\bigr).
$$
Indeed, $\nabla_{\HH^n} g_j$ is bounded on $\overline B(\bar z_j,1)$
and $|g_j|\le1+2\ell$ on $\HH^n$.
{ For $z\in\overline B(\bar z_1,2ah)$, subtracting \eqref{eq:cancel}
and applying \eqref{eq:joint} at $u=0,1,2$ gives}
$$
 \begin{aligned}
 \EE_{\mathbb Q_z}\mathscr D
 &\le 3\sum_{j=1}^3\EE_{\mathbb Q_z}
  |V_{j-1}^{-1}g_j(Z_j)-\bar V_{j-1}^{-1}g_j(\bar z_j)|^2\\
 &\le C_n\big({\rho}(z,\bar z_1)^2+\tau\big)
 \le C_n(4a^2+1)\tau .
 \end{aligned}
$$
As $a$ depends only on $n$ and $L\tau=1$, \eqref{eq:weight}
now yields
$$
 \begin{aligned}
 {\nu_o}[e^{L\Phi}J]
 &\le C_n C_L\int_{\overline B(\bar z_1,2ah)}
                (1+L\EE_{\mathbb Q_z}\mathscr D)\,d\vol(z)\\
 &\le C_n C_L(1+L\tau)\vol(\overline B(\bar z_1,2ah))
 \le C_n C_L h^n.
 \end{aligned}
$$
Here we have used the fact that
$\vol(\overline B(\bar z_1,r))\asymp_n r^n$ for $0<r\le1/4$.

{It now follows from \eqref{eq:mass} and Lemma~\ref{lem:energy} that}
$$
 \cE(F_L)\le C_n L
 \frac{{\nu_o}[\ind_{\mathcal B_{2a}} e^{L\Phi}(1+L\mathscr D)]}{\nu_o(G^2)}
 \le C_nL .
$$

By \eqref{eq:outer} and \eqref{eq:weight},
$$
 \log(C_Lh^n)=2\log p_{t_1}(L/2)+L\ell^2
 -\tfrac n2\log L+O_n(1)=-\tfrac12L^2+O_n(L).
$$
On $\mathcal B_{2a}$ we have $\mathbf Z\in K^3$, so
$|\Phi(\mathbf Z)|\le C_n$. Hence \eqref{eq:mass} gives{, for all sufficiently large $L$,}
$$
 \begin{aligned}
 {\nu_o}(\mathcal B_{2a})
 &\le e^{C_n L}{\nu_o}[\ind_{\mathcal B_{2a}}e^{L\Phi}]
 \le e^{-L^2/2+C_n L},\\
 \|F_L\|_\infty^2&\le e^{C_n L}/\nu_o(G^2)
 \le e^{L^2/2+C_n L}\le e^{L^2}.
 \end{aligned}
$$
Let $A=\mathcal B_{2a}$. Since $\nu_o(F_L^2)=1$ and $F_L=0$
on $A^c$, by Jensen's inequality with respect to
$\nu_o(\,\cdot\mid A)$, we obtain
$$
 \begin{aligned}
 \Ent_{\nu_o}(F_L^2)
 &=\nu_o(A)\int_A F_L^2\log F_L^2\,\frac{d\nu_o}{\nu_o(A)}\\
 &\ge \log\frac{1}{\nu_o(A)}
 \ge \frac{L^2}{2}-C_nL\ge\frac{L^2}{4}
 \end{aligned}
$$
for all sufficiently large $L$. This completes the proof of
\eqref{eq:goal} modulo Lemma~\ref{lem:transport}.

\Needspace{6\baselineskip}
\subsection{Parallel translation and the lower bound}
\label{sec:transport}

\begin{proof}[Proof of Lemma~\ref{lem:transport}]
{ Fix $L>2$ and $z\in \HH^n$. Identify $O(\HH^n)$ with
$\mathcal W=\HH^n\times O(n)$ via $(y,O)\mapsto E(y)O$. Put
$$
 O_u=E(Y_u)^{-1}V_u,\qquad W_u=(Y_u,O_u)\in\mathcal W,
 \quad 0\le u\le2 .
$$
For $w=(y,O)\in\mathcal W$, let $H_k(w)$ be the unique horizontal
vector satisfying $d\pi_w H_k(w)=E(y)Oe_k$, $1\le k\le n$.
Under $\mathbb P_z$, $W$ has generator $\tau\mathcal L$, where
\postdisplaypenalty=10000
$$
 \mathcal L=\tfrac12\sum_{k=1}^n H_k^2,\qquad
 \mathcal L(f\circ\pi)=\tfrac12(\Delta f)\circ\pi,\quad f\in C^\infty(\HH^n),
$$
by \cite[Propositions~3.1.2 and 3.2.2]{Hsu}.}

For $i-1\le u\le i$, $i=1,2$, define
$$
 b(u)=\sum_{j<i}b_j+B_i(Y_u)-B_i(Y_{i-1}).
$$
The two definitions coincide at $u=1$. On the interval
$(i-1,i)$, It\'{o}'s formula and the identities
$\Delta B_i=-(n-1)$ and $ |\nabla_{\HH^n} B_i|=1$ show that
the drift of $b$ is $- (n-1)\tau/2$ and that its quadratic
variation has density $\tau$. Consequently,
{\postdisplaypenalty=10000
$$
 \mathcal N_u=b(u)+\frac{n-1}{2}\tau u,
 \qquad [\mathcal N]_u=\tau u,
$$}
{ is a continuous $(\mathcal G_u,\mathbb P_z)$-local martingale on $[0,2]$.}
Set $v=L\ell$. Since $[\mathcal N]_u=\tau u$ is
deterministic, Novikov's condition is automatic, and the exponential
local martingale
$$
 \mathcal M_u=\exp\left\{v\mathcal N_u-
                    \frac{v^2\tau u}{2}\right\}
$$
is a true martingale on $[0,2]$; see
\cite[Example~1.1.12]{Hsu}. At time $u=2$,
$$
 \mathcal M_2=\exp\left\{L\ell\sum_{i=1}^2 b_i+(n-1)\ell-L\ell^2\right\},
 \qquad \EE_{\mathbb P_z}\mathcal M_2=1 .
$$
Thus $\mathcal M_2$ is a probability density and defines the
measure $\mathbb Q_z$ in \eqref{eq:tilt}.

{ For $i=1,2$, set $I_i=(i-1,i)$ and
$$
 H^{(i)}=\sum_{k=1}^n H_k(B_i\circ\pi)\,H_k,\qquad
 d\pi_w H^{(i)}(w)=\nabla_{\HH^n} B_i(\pi(w)),\quad w\in\mathcal W.
$$
Writing $H_kB_i=H_k(B_i\circ\pi)$, we have, for
$f\in C_c^\infty(\mathcal W)$ and $u\in I_i$,}
$$
 d[\mathcal M,f(W)]_u
 =\mathcal M_u v\tau\sum_k (H_k B_i)(W_u)(H_kf)(W_u)\,du .
$$
By the product rule the drift of $\mathcal M_u f(W_u)$ under
$\mathbb P_z$ is
$$
 \mathcal M_u\big(\tau\mathcal L f+v\tau H^{(i)}f\big)(W_u)\,du .
$$
{ Since $\mathcal M_u=\left.d\mathbb Q_z/d\mathbb P_z\right|_{\mathcal G_u}$
and $v\tau=\ell$, Girsanov's theorem gives the generator under $\mathbb Q_z$,
$$
 \mathcal A_u f=\tau\mathcal L f+\ell H^{(i)}f,\qquad
 (u,f)\in I_i\times C_c^\infty(\mathcal W),\quad i=1,2.
$$\par}

On $i-1<u<i$ the drift $\ell H^{(i)}$ generates the reference
curve. In fact, write $\bar V_u=E(\bar Y_u)\bar O_u$ and
$\bar W_u=(\bar Y_u,\bar O_u)$. Then
$$
 \dot{\bar W}_u=\ell H^{(i)}(\bar W_u),\qquad
 \bar W_0=(\bar z_1,I).
$$

{ For $(u,w)\in[0,2]\times\mathcal W$, $w=(z',O)$, set}
$$
 r(u,w)=|w-\bar W_u|^2
 =|z'-\bar Y_u|_{\RR^n}^2+\sum_{k,l}|O_{kl}-(\bar O_u)_{kl}|^2 .
$$
{ Choose $\epsilon>0$ such that
$$
 K_\epsilon:=\{w\in\mathcal W:\min_{0\le u\le2}r(u,w)\le4\epsilon^2\}
 \Subset\mathcal W .
$$
For $(u,w)\in I_i\times K_\epsilon$, $i=1,2$,}
$$
 \begin{aligned}
 (\partial_u+\tau\mathcal L+\ell H^{(i)})r
 &=\tau\mathcal Lr+
  2\ell\langle w-\bar W_u,H^{(i)}(w)-H^{(i)}(\bar W_u)\rangle\\
 &\le C_n\tau+C_nr .
 \end{aligned}
$$
The inequality follows because $\mathcal Lr$ is bounded on the
chosen compact neighbourhood and the vector fields $H^{(i)}$ are
Lipschitz there.

{ For $b\ge0$ and $(u,w)\in[0,2]\times\mathcal W$, set}
$$
 \vartheta(b)=\int_0^b\eta(t/\epsilon^2)\,dt,\qquad
 R(u,w)=\vartheta(r(u,w)).
$$
{ With $r=r(u,w)$, we have
$$
 R=r\quad(r\le\epsilon^2),\qquad
 R\ge\epsilon^2\quad(r\ge\epsilon^2),\qquad
 R=\vartheta(4\epsilon^2)\quad(r\ge4\epsilon^2).
$$
On $I_i\times K_\epsilon$, the chain rule gives
$$
 (\partial_u+\mathcal A_u)R
 =\vartheta'(r)(\partial_u+\mathcal A_u)r
 +\tfrac{\tau}{2}\vartheta''(r)\sum_{k=1}^n|H_kr|^2 .
$$
Since $H_kr$ is bounded there and $\vartheta''$ vanishes off
$[\epsilon^2,4\epsilon^2]$, we obtain on $I_i\times\mathcal W$,}
$$
 (\partial_u+\tau\mathcal L+\ell H^{(i)})R
 \le C_n(\tau+R),\qquad i-1<u<i.
$$
Set $m(u)=\EE_{\mathbb Q_z}R(u,W_u)$. The martingale term in
It\^o's formula has bounded coefficients, because the derivatives of
$R$ vanish outside that compact neighbourhood. Applying the formula on
each of the two intervals and using continuity at $u=1$, we obtain
for $0\le u\le2$
$$
 \begin{aligned}
 m(u)&=R(0,(z,I))+\sum_{i=1}^2\int_{[0,u]\cap[i-1,i]}
 \EE_{\mathbb Q_z}\big[(\partial_t+\tau\mathcal L+\ell H^{(i)})R(t,W_t)\big]\,dt\\
 &\le R(0,(z,I))+C_n\tau u+C_n\int_0^u m(t)\,dt .
 \end{aligned}
$$
If ${\rho}(z,\bar z_1)\le1/4$, then
$R(0,(z,I))\le|z-\bar z_1|_{\RR^n}^2\le C_n {\rho}(z,\bar z_1)^2$.\newline
Hence by Gronwall's inequality
$$
 \sup_{0\le u\le2}m(u)\le C_n\big({\rho}(z,\bar z_1)^2+\tau\big).
$$

It remains to compare $R$ with the two terms in \eqref{eq:joint}.
{ For $u\in[0,2]$, define
$$
 A_u:\HH^n\to O(n),\qquad A_u(z')=E(z')^{-1}P_{\bar Y_u z'}\bar V_u .
$$
Then $A_u(\bar Y_u)=\bar O_u$. Smooth dependence of $P_{xy}$ on
$(x,y)\in (\HH^n)^2$ gives a uniform bound on $dA_u$ near $\bar Y_u$.
Hence, for $r(u,w)\le\epsilon^2$,}
$$
 \begin{aligned}
 {\rho}(z',\bar Y_u)&\le C_n|z'-\bar Y_u|_{\RR^n},\\
 \|E(z')O-P_{\bar Y_u z'}\bar V_u\|_{\rm op}
 &\le \|O-\bar O_u\|_{\rm op}+ C_n|z'-\bar Y_u|_{\RR^n}.
 \end{aligned}
$$
The sum of the squares of the two left hand sides is bounded by
$C_n r(u,w)=C_n R(u,w)$. Elsewhere $R\ge\epsilon^2$. Here the
truncated squared distance is at most one and the difference of two
isometries has norm at most two. Thus the integrand in \eqref{eq:joint} is
bounded by $C_n R(u,W_u)$ everywhere. Taking expectations under
$\mathbb Q_z$ and then the supremum over $0\le u\le2$ proves
the lemma.
\end{proof}

\Needspace{10\baselineskip}
\begin{proof}[Proof of Theorem~\ref{thm:sharp}]
The upper bound in \eqref{eq:rate} follows from Theorem~\ref{thm:main}.
{ Choose $L_0\ge4$ such that \eqref{eq:goal} holds for $L\ge L_0$.
For $0<s<\min\{s_n,e^{-L_0^2}\}$, put $L=\sqrt{\log(1/s)}$.
Then $s\|F_L\|_\infty^2\le se^{L^2}=1$. Since}
$\beta_{\infty,*}(s)$ is admissible, applying its defining
inequality to~$F_L$~yields
$$
 \frac{L^2}{4}
 \le \beta_{\infty,*}(s)\,\cE(F_L,F_L)+1
 \le C_nL\beta_{\infty,*}(s)+1.
$$
Consequently,
$$
 \beta_{\infty,*}(s)
 \ge \frac{L^2/4-1}{C_nL}
 \ge c_n\sqrt{\log(1/s)}
$$
for all sufficiently small $s$, which proves the lower bound
in \eqref{eq:rate}. If an ordinary logarithmic Sobolev inequality
held with constant $C$, then $C$ would be admissible in
the weak inequality for every $s\in(0,s_n)$. Hence
$\beta_{\infty,*}(s)\le C$, contradicting the lower bound
as $s\downarrow0$.
\end{proof}

\end{document}